\documentclass{amsart}
\usepackage{amsmath, amssymb, amsthm}
\usepackage[table]{xcolor}
\usepackage{graphicx}
\usepackage{float}
\usepackage{array}
\usepackage{hyperref}
\usepackage{tikz}
\usepackage{adjustbox}
\usepackage{quiver}
\usepackage{fullpage}

\newtheorem{theorem}{Theorem}
\newtheorem{lemma}{Lemma}

\theoremstyle{definition}
\newtheorem{definition}[theorem]{Definition}
\newtheorem{example}[theorem]{Example}

\newcommand{\defword}[1]{\emph{#1}}

\newcommand{\Z}{\ensuremath{\mathbb{Z}}}
\newcommand{\N}{\ensuremath{\mathbb{N}}}
\newcommand{\calD}{\ensuremath{\mathcal{D}}}
\newcommand{\calS}{\ensuremath{\mathcal{S}}}
\newcommand{\calA}{\ensuremath{\mathcal{A}}}
\newcommand{\calL}{\ensuremath{\mathcal{L}}}

\title{(Don't) Mind the Gap II: More on the complexity of gapped digit substitutions}
\author{Enya McCarthy} 
\author{May Mei}

\begin{document}

\begin{abstract}
We investigate behaviors of a specific family of gapped digit substitutions, such as the existence of fixed points and patches of consecutive digits.  We also look at predicting the location of patches in the integers and the length of the longest patch of consecutive digits, which we will refer to as the \emph{central patch}. Having established a sufficient condition to discuss arbitrarily long sequences of symbols, we present numerical results about word \emph{complexity}.
\end{abstract}

\maketitle
\section{Introduction}
Have you ever arrived to a doctor's appointment way too early and noticed that there were two cars parked next to each other, one in the grass (even though there were a crazy amount of spots open in the lot) and one in a parking spot labeled 0, and then a third car was parked in parking spot 4? Then all of the sudden three more cars roll into the lot, one parks in grass exactly two parking spots worth of distance to the right of the car already parked in the grass, another directly to the right of this new car parked in the grass, and another car parks in parking spot 1. No? Neither have we since that would be really strange behavior.

This musing on the nature of contiguity was integral to \cite{FMY26}, which explored the complexity of sequences generated via so-called \defword{gapped digit tilings} and presented a method to recode such objects into standard substitution sequences. In this paper we extend this work to a larger family of tilings. We begin in Section~\ref{sec:background} with general background on the topic. In Section~\ref{sec:fixedpoints} we prove some necessary lemmas, analogous to a key observation in \cite{FMY26}, while highlighting the challenges of tackling the problem on a larger family. Finally, we give compute a necessary bound in Section~\ref{sec:patches} and present numerical results in Section~\ref{sec:complexity}.

\section{Background}\label{sec:background}
In order to discuss these mathematical concepts, we introduce relevant notions and definitions in this section. Recall the following convention for set addition and set multiplication (by a scalar). Let $A$ and $B$ be subsets of $\Z$. Recall  The set $A+B$ is the collection of all pairwise sums of elements, that is $A+B:=\{a+b\ |\ a \in A \text{ and } b\in B\}$. Similarly, if $a \in \mathbb{Z}$, we say $aB:=\{ab\ |\ b \in B\}$.

Let $Q \in \N$ with $Q>1$. We call $Q$ the \defword{expansion constant}. Let $\calD \subseteq \Z$ such that the elements of $\calD$ form a full set of coset representatives modulo $Q$. We call $\calD$ the \defword{digit set}. Let $A \subseteq \Z$. Define $\calS(A):=QA+\calD$. Let $\calD_0:=\calD$ and define $\calD_n:=\calS(\calD_{n-1})$ for $n\geq1$. We call $\calS$ a \defword{substitution rule}. For the duration of this paper, we assume $Q=3$ and vary the digit set.

\begin{example}\label{ex:contiguous}
    For example, let $Q=3$, $\calD=\{-1,0,1\}$, and $\calS$ be the associated substitution. Then 
    \begin{align*}
        \calD_1 &= \calS(\calD_0)\\
        &=3\{-1,0,1\}+\{-1,0,1\}\\
        &=\{-3,0,3\}+\{-1,0,1\}\\
        &=\{-4,-3,-2\} \cup \{-1,0,1\} \cup \{2,3,4\}\\
        &=\{-4,-3,-2,-1,0,1,2,3,4\}
    \end{align*}
\end{example}

This is a basic example is what would be referred to as \defword{constant-length substitutions} and can be more directly thought of as placing a block at the origin and inflating that block by a factor of three and subdividing into three blocks, each identical to the original. In the broader literature, this is the object most people are referring to when they say ``substitution.'' This process may be iterated {\it ad infinitum}. A more interesting example, at least to us, involves a non-contiguous digit set. 

\begin{example}\label{ex:gapped}
    For example, let $Q=3$, $\calD=\{-1,0,4\}$, and $\calS$ be the associated substitution. Then 
    \begin{align*}
        \calD_1 &= \calS(\calD_0)\\
        &=3\{-1,0,4\}+\{-1,0,4\}\\
        &=\{-3,0,12\}+\{-1,0,4\}\\
        &=\{-4,-3,1\} \cup \{-1,0,4\} \cup \{11,12,16\}\\
        &=\{-4,-3,-1,0,1,4,11,12,16\}
    \end{align*}
\end{example}

One may assign colors or letters to each location and ask about which patterns may be obtained, reading off what we see from left to right. But what happens if we hit a gap? Do we simply say ``Here Be Dragons'' and stay away? No! We look for instances in which these gaps (eventually) fill in. We say the elements of a subset of integers form a \defword{contiguous patch}, or simply \defword{patch} if they are consecutive. In Example~\ref{ex:gapped}, $\calD_0$ has a patch of length 2, while $\calD_1$ has a patch of length 3. This leads to a natural question: How can one predict when contiguous patches grow in length under iterations of the substitution rule? How can we guarantee patches of arbitrarily long length?

\section{Fixed Points and 2-Cycles}\label{sec:fixedpoints}
To tackle this question of increasing patch size, we introduce another concept. Given a function $f: X \to X$, we say, in general, that $x\in X$ is a \defword{fixed point} of $f$ if $f(x)=x$. As substitution rules map sets to sets, by abuse of notation, we say that $x \in \Z$ is a fixed point of $\calS$ if $x \in \calS(\{x\})$.

\begin{example}\label{ex:fixed}
    Using the substitution rule from Example~\ref{ex:gapped}, the integer $-2$ is a fixed point of $\calS$. That is, $-2 \in \calS(\{-2\})=\{-7, -6, -2\}$.
\end{example}

The observation in Example~\ref{ex:fixed} is vital to making arguments about the growth contiguous patches in \cite{FMY26}, which focuses on the digit set in Example~\ref{ex:gapped}. So, we now investigate this further in the more general setting of $Q=3$ and $\calD=\{-1,0,3\ell+1\}$. We denote the related substitution $\calS^{3\ell+1}$ when we refer to a specific digit set. If it provides clarity, the notation $\calD_k^{3\ell+1}$ indicates the $k^\text{th}$ iteration of the digit set whose last element is $3\ell+1$. When it is clear from context, we omit the superscript and subscript.

\begin{lemma}\label{lem:fixedpoint}
Let $Q=3$ and let $\calD^a=\{-1,0,a\}$. If $a$ is odd, the only fixed point of $\calS^a$ is 0. 
\end{lemma}

\begin{proof}
Let $Q$ and $\calD^a$ be as in the hypothesis of this lemma. By definition, $a \equiv 1\pmod{3}$. Suppose an integer $x\neq0$ is a fixed point of $\calS^a$. It must be the case that $3x+b=x$ for $b \in \calD^a$. This leads to three cases: If $3x-1=x$, then we have that $x=\frac{1}{2}$. But $x$ is, by hypothesis, an integer. If $3x+0=x$ then that $x=0$. But $x$ is, by hypothesis, nonzero. Finally, consider the case that $3x+a=x$. Then, 
    \begin{align*}
        3x+a &= x\\
        3x+(2y+1) &= x \text{ for {}} y \in \mathbb{Z}\\ 
        2x &= -2y-1\\
        x &= -y - \frac{1}{2}.       
    \end{align*}
But, again, $x$ is, by hypothesis, an integer. Thus, the only fixed point of $\calS^a$ is 0.
\end{proof}

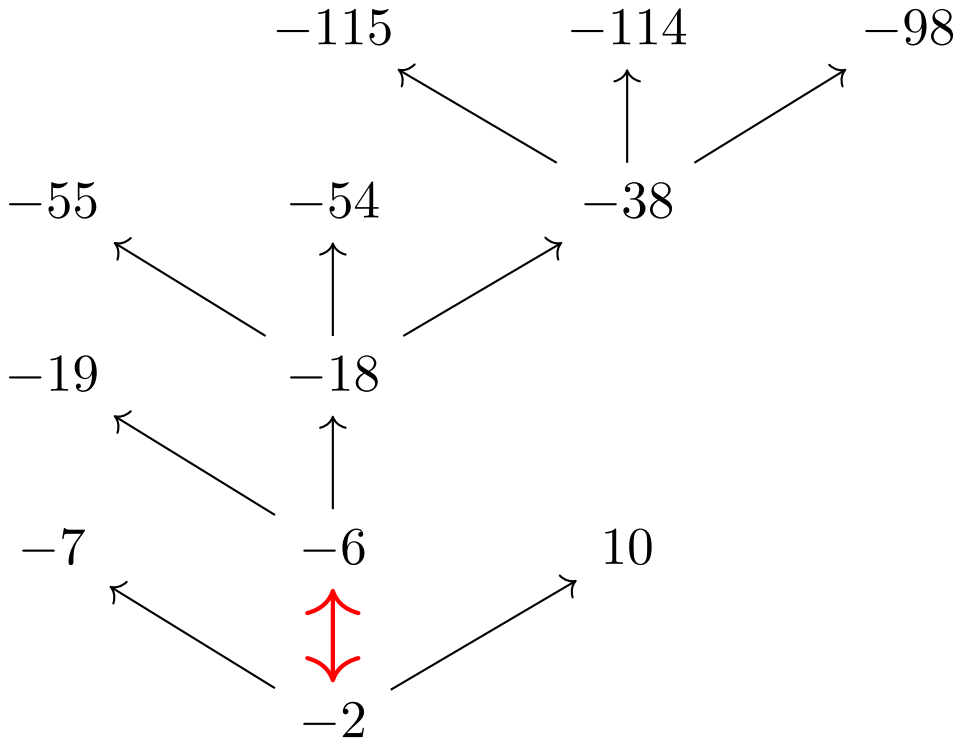
\begin{figure}[ht]
\[\begin{tikzcd}[column sep=small, row sep=small]
	&& {-115} && {-114} && {-98} \\
	\\
	{-55} && {-54} && {-38} \\
	\\
	{-19} && {-18} \\
	\\
	{-7} && {-6} && 10 \\
	\\
	&& {-2}
	\arrow[from=3-5, to=1-3]
	\arrow[from=3-5, to=1-5]
	\arrow[from=3-5, to=1-7]
	\arrow[from=5-3, to=3-1]
	\arrow[from=5-3, to=3-3]
	\arrow[from=5-3, to=3-5]
	\arrow[from=7-3, to=5-1]
	\arrow[from=7-3, to=5-3]
	\arrow[from=9-3, to=7-1]
	\arrow[color=red,tail reversed, thick, from=9-3, to=7-3]
	\arrow[from=9-3, to=7-5]
\end{tikzcd}\]
\caption{Diagram for digit set $\calD=\{-1,0,16\}$ in which an arrow indicates the image of an integer under $\calS$. Note the 2-cycle between $-2$ and $-6$.}\label{fig:tree}
\end{figure}

The proof of Lemma~\ref{lem:fixedpoint} reveals that if $a$ is even, the corresponding substitution rule $\calS^a$ with fixed point at $-\frac{a}{2}$. Computationally, one may verify that contiguous patches corresponding to digit sets $\{-1,0,4\}$ and $\{-1,0,10\}$ begin immediately a fixed point at $\frac{a}{2}+1$. This leads to a tantalizing possibility. However, expanding our collection of examples by one reveals that this is not true for digit set $\{-1,0,16\}$, which has a fixed point at $-8$. One might expect that a patch beginning at $-7$, but $-7 \notin \calD^{16}_{k}$ for any $k \in \N$. Upon further investigation, see Figure~\ref{fig:tree}, $-7$ is in $\calS^{16}(-2)$ where $-2$ is in a 2-cycle with $-6$. In general, given a function $f: X \to X$, we say, in general, that $x\in X$ is an element of \defword{$n$-cycle} if $x$ is a fixed point of $f^n$. As we adjusted the definition of fixed point, so too must we adjust the definition of $n$-cycle. 

\begin{figure}[ht]
\begin{tikzpicture}
\filldraw[red!40!white] (1,0) rectangle (2,1);
\filldraw[red!40!white] (2,0) rectangle (3,1);
\filldraw[red!40!white] (3,0) rectangle (4,1);
\filldraw[red!40!white] (6,0) rectangle (7,1);
\filldraw[red!40!white] (7,0) rectangle (8,1);
\filldraw[red!40!white] (8,0) rectangle (9,1);
\filldraw[red!40!white] (9,0) rectangle (10,1);
\draw (0,0)rectangle (1,1);
\draw (4,0) rectangle (6,1);
\draw (10,0) rectangle (11,1);
\draw (1,0) rectangle (2,1);
\draw (2,0) rectangle (3,1);
\draw (3,0) rectangle (4,1);
\draw (6,0) rectangle (7,1);
\draw (7,0) rectangle (8,1);
\draw (8,0) rectangle (9,1);
\draw (9,0) rectangle (10,1);
\draw (0,-0.25) -- (0,0);
\draw (5,-0.25) -- (5,1);
\draw (1,-0.25) -- (1,0);
\draw (2,-0.25) -- (2,0);
\draw (3,-0.25) -- (3,0);
\draw (4,-0.25) -- (4,0);
\draw (6,-0.25) -- (6,0);
\draw (7,-0.25) -- (7,0);
\draw (8,-0.25) -- (8,0);
\draw (9,-0.25) -- (9,0);
\draw (10,-0.25) -- (10,0);
\node at (0,-0.5) {-119};
\node at (1,-0.5) {-118};
\node at (2,-0.5) {-117};
\node at (3,-0.5) {-116};
\node at (4,-0.5) {-115};
\node at (5,-0.5) {-114};
\node at (6,-0.5) {-113};
\node at (7,-0.5) {-112};
\node at (8,-0.5) {-111};
\node at (9,-0.5) {-110};
\node at (10,-0.5) {-109};
\end{tikzpicture}
\caption{Preimage of the central patch of $\calD_6$ for $\calD=\{-1,0,16\}$}\label{fig:preimage}
\end{figure}
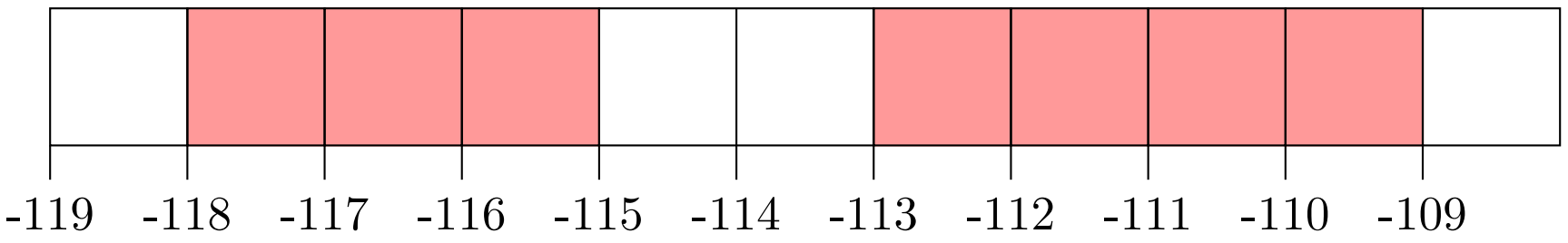

Looking further at how fixed points can affect contiguous patches lets continue to consider $\calD^{16}=\{-1,0,16\}$. A contiguous patch of $\calD_6^{16}$ is $\{-340,\dots,-330\}$. In Figure~\ref{fig:preimage}, we see the preimage of his patch which turns out to be two patches separated by two digits, $-115$ and $-114$. Yet here, where this gap occurs is significant. Looking back at Figure~\ref{fig:tree}, $-115$ and $-114$ are in the orbit of $-6$ under $\calS^{16}$ which is ``trapped'' in a 2-cycle with $-2$. So what if $-114$ and $-115$ were not generated by this 2-cycle? We could expect that these two patches were actually one contiguous patch $\{-118, \dots, -109\}$ creating a consistent pattern for the location of contiguous patches at an earlier iteration.

\begin{lemma}
    A substitution rule corresponding to digit set $\calD=\{-1,0,3\ell+1\}$ has a 2-cycle if and only if $\ell \equiv 6 \pmod{8}$ or $\ell \equiv 5 \pmod{8}$. 
\end{lemma}

\begin{proof}
    Consider such a digit set $\calD=\{-1,0,3\ell+1\}$. such that $\calD$ has a 2-cycle. Then there exist distinct integers $x,y$ such that $3x+a=y$ and $3y+b=x$ for distinct $a,b \in \calD$. Thus we have the following three cases: 

\noindent Case 1: $3x-1=y$ and $3y=x$:
\begin{align*}
    y &= 3(3y)-1\\
    8y &= 1
\end{align*}

\noindent Case 2: $3x-1=y$ and $3y + 3\ell +1 = x$ 
\begin{align*}
    y &= \frac{-9\ell-2}{8}\\
    x&= \frac{-3\ell+2}{8}.
\end{align*}

\noindent Case 3: $3x=y$ and $3y+3\ell+1=x$
\begin{align*}
    x &= \frac{-3\ell-1}{8}\\
    y &= \frac{-9\ell-3}{8}.
\end{align*}
In Case 1, there are no integer solutions. Applying the Extended Euclidean Algorithm to Cases 2 and 3 yields that $\ell \equiv 6\pmod{8}$ and $\ell \equiv 5 \pmod{8}$, respectively.

Now, in the other directly, let $\calD=\{-1,0,3\ell+1\}$ be a digit set such that $\ell \equiv 6 \pmod{8}$. Then $\ell=8k+6$ for some $ k \in \mathbb{Z}$. Note that we may write $\calD$ so that $\calD=\{-1,0,24k+16\}$. Consider integers $-3k-2$ and $-9k-7$. Then, \begin{align*}
    3(-3k-2)-1 &= -9k-7 \text{ and,}\\
    3(-9k-7) + (24k+19) &= -3k-2.
\end{align*}
In the case that that $\ell \equiv 5 \pmod{8}$, we rewrite $\calD$ as $\calD=\{-1,0,24k+16\}$ and observe, \begin{align*}
   3(-3k-2) &= -9k-6 \text{ and,}\\
   3(-9k-6) + (24k+16) &= -3k-2.
\end{align*}
Both of these cases admit a 2-cycle.
\end{proof}

\section{Contiguous Patches}\label{sec:patches}
Our preceding observations lead us to suspect that there is no simple way to predict at which iteration we will see a consistent pattern for the central patch. So we instead want to ask, is the threshold is for the contiguous patch length for $\calD_k$ so that can we guarantee the image under $\calS$ contains a longer patch? This guarantees arbitrarily long patches. Stated differently, we want an integer for $j$ such that that \begin{align*}
(i+j)-1 < 3i+3j+1-(3i+3\ell-1).
\end{align*}
Let $d_k$ denote the length of the longest patch of $\calD_k$. Once we meet the threshold criteria that $d_k \geq \lfloor\frac{3\ell+4}{2} \rfloor$ , we can then easily find the size and location of the contiguous patch of $\calD_{k}$. Note here we define the ceiling function such that $\lfloor x \rfloor=n$ where $n$ is an integer such that $n \leq x < n+1$. 

\begin{lemma}[Central Patch Lemma]\label{lem:CPL}
  Let $Q=3$ and $\calD=\{-1,0,3\ell+1\}$, $\ell \in \N$. For $d_k \geq \lfloor\frac{3\ell+4}{2} \rfloor$, the central patch of $\calD_k$ is the set $\{3^{k-m}\cdot x_m + (3 \ell -1) \cdot \frac{3^{k-m}-1}{2}, \dots, 3^{k-m} \cdot (x_m+d_m)-\frac{3^{k-m}+1}{2}\}$ where $d_{m-1} < \lfloor\frac{3\ell+4}{2} \rfloor\leq d_m$ and $x_m$ is the first consecutive digit in the consecutive patch of $\calD_m$.
\end{lemma}

\begin{proof}
    Suppose we apply the substitution rule, then if $\calD_{k}$ contains the consecutive digits $\{i, \dots i +j\}$ then $\calD_{k+1}$ contains the consecutive digits $\{3i+3\ell-1, \dots , 3i+3j+1\}$. Suppose we have the that $\calD_m$ contains consecutive digits beginning at $x_m$, then $\calD_{m+1}$ contains consecutive digits beginning at $3x_m+3\ell-1$ and $\calD_{m+2}$ contains consecutive digits beginning at $3x_{m+2}$. We can rewrite this as the recursive formula:

    \begin{align*}
        x_m &=x_m\\
        x_{k+1} &= 3x_k+3\ell-1.
    \end{align*} The geometric formula shows that \begin{align*}
        x_k &= 3^{k-m}\cdot x_m + (3\ell -1)\cdot \sum^{k-m-1}_{n=0}3^{n} = 3^{k-m}\cdot x_m + (3\ell -1)\cdot\frac{3^{k-m}-1}{2}.
    \end{align*}

Notice once we have $d_{k} \geq \lfloor\frac{3\ell+4}{2} \rfloor$  then $d_k < d_{k+1}$. This guarantees that for consecutive digits $\{i, \dots, i+j\}$ in $D_{k}$ there will be consecutive digits $\{3i+3\ell -1, \dots, 3i+a\}$. Then, more specifically, if $D_{k}$ contains $j+1$ consecutive digits, $\calD_{k+1}$ contains $3j - 3\ell + 3$ consecutive digits. We have that $\calD_m$ contains $d_m$ consecutive digits, so that $\calD_{m+1}$ contains $3d_m-3\ell$ consecutive digits. We can rewrite this as the recursive formula:
    \begin{align*}
        d_m &= d_m\\
        d_{k+1} &=3d_k-3\ell.
    \end{align*} The geometric formula shows that \begin{align*}
        d_{k} &= 3^{k-m}\cdot d_m - 3\ell \cdot \sum^{k-m-1}_{n=0}3^{n} = 3^{k-m}\cdot d_m - 3 \ell \cdot \frac{3^{k-m}-1}{2}.
    \end{align*} Therefore $\calD_{k}$ contains consecutive digits $\{3^{k-m}\cdot x_m + (3 \ell -1) \cdot \frac{3^{k-m}-1}{2}, \dots, 3^{k-m} \cdot (x_m+d_m)-\frac{3^{k-m}+1}{2}\}$.
\end{proof}

\begin{table}[ht]
    \begin{tabular}{|c|c|c|c|c|}
    \hline 
    $\calD$ & $\lfloor \frac{3\ell+4}{2}\rfloor$ & $a$ & $d_{a-1}$ & $d_a$\\
    \hline
    \hline
    $\{-1,0,1\}$ & 2 & 0 & & 3\\
    \hline
    $\{-1,0,4\}$ & 3 & 0 & & 2\\
    \hline
    $\{-1,0,7\}$ & 5 & 2 & 2 & 6\\
    \hline
    \rowcolor{yellow}$\{-1,0,10\}$ & 6 & 2 & 2 & 6\\
    \hline
    $\{-1,0,13\}$ & 8 & 4 & 6 & 8\\
    \hline
    $\{-1,0,16\}$ & 9 & 6 & 8 & 11\\
    \hline
    $\{-1,0,19\}$ & 11 & 6 & 10 & 18\\
    \hline
    $\{-1,0,22\}$ & 12 & 6 & 11 & 20\\
    \hline
    $\{-1,0,25\}$ & 14 & 4 & 6 & 18\\
    \hline
\end{tabular}
\caption{Threshold lengths for digit sets $\{-1,0,1\}$ through $\{-1,0,25\}$ where $d_{a-1}<\lfloor\frac{3\ell+4}{2} \rfloor \leq d_a$ and $d_a$ is the computationally observed length such that $\{i, \dots , i+j \} \mapsto \{3i+3\ell-1, \dots, 3i+3j+1\}$.}\label{tab:threshold}
\end{table}

To concretize Lemma~\ref{lem:CPL}, we look at digit sets $\{-1,0,3\ell+1\}$ where $3\ell+1$ is between 1 and 25 in Table~\ref{tab:threshold}. For each set we can see that the threshold is actually indicative of the lengths of the central patterns where we see our pattern described in Lemma~\ref{lem:CPL} begin. It is worth remarking that this threshold is actually an upper bound for the phenomena described in Lemma~\ref{lem:CPL}, an iteration number in which patches are guaranteed to grow. Consider the digit set $\calD^{10}=\{-1,0,10\}$. Here we see that the threshold is length $6$. If we go to Table 2 column 6, we see that $d_2^{10}=6$ and $d_1^{10}=2$. So the threshold is met at iteration 2. Notice if we take this specific case a brute force it, it is the iteration in which the consecutive patch of $\calD_2^{10}$, $\{i,\dots,i+j\}=\{-5,\dots,0\}$ then maps to the consecutive patch of $\calD_3^{10}=\{3i+8, \dots , 3i+3j+1\}$.\\

\begin{table}
\centering
\begin{tabular}{|c||c|c|c|c|c|c|}
\hline
    $k$ & $d^1_{k}$ & $ \calD^1_k$ & $d^4_k$ & $\calD^4_k$ & $d^7_k$ & $\calD^7_k$\\
    \hline 
    \hline
    0 & \cellcolor{yellow}3 & \cellcolor{yellow} $\{-1,\dots,1\}$ & \cellcolor{yellow} 2 & \cellcolor{yellow} $\{-1,0\}$ & 2 & $\{-1,0\}$ \\
    \hline 
    1 & 9 & $\{-4,\dots,4\}$ & 3 & $\{-1,\dots,1\}$ &  2 & $\{-4,-3\}$ \\
    & & & &  &  & $\{-1,0\}$ \\
    & & & & &  & $\{20,21\}$ \\
    \hline 
    2 & 27 & $\{-13,\dots,13\}$ & 6 & $\{-1,\dots,4\}$ & \cellcolor{yellow}6 & \cellcolor{yellow}$\{-5,\dots,0\}$ \\
    \hline
    3 & 81 & $\{-40,\dots,40\}$ & 15 & $\{-1,\dots,13\}$ & 12 &$\{-10,\dots,1\}$ \\
    \hline 
    4 & 243 & $\{-121,\dots,121\}$ & 42 & $\{-1,\dots,40\}$ & 30 & $\{-25,\dots,4\}$\\
    \hline
    5 & 729 & $\{-364,\dots,364\}$ & 123 & $\{-1,\dots,121\}$ & 84 & $\{-70, \dots, 13 \}$ \\
    \hline 
    6 & 2187 & $\{-1093, \dots , 1093\}$ & 366 & $\{-1, \dots ,  -364\}$ & 246 & $\{-205, \dots , 40 \}$ \\
    \hline
    7 & 6561 & $\{-3280, \dots , 3280\}$ & 1095 & $\{-1, \dots , 1093 \}$ & 732 & $\{-610, \dots, 121 \}$ \\
    \hline 
    8 & 19683 & $\{-9841, \dots , 9841 \}$ & 3282 & $\{-1, \dots, 3280 \}$ & 2190 & $\{-1825, \dots , 364 \}$\\
    \hline
    9 & 59049 & $\{-29524, \dots 29524\}$ & 9843 & $\{-1, \dots 9841\}$ & 6564 & $\{-570, \dots, 1093\}$\\
    \hline
    10 & 177147 & $\{-88573, \dots, 88573\}$ & 29526 & $\{-1, \dots, 29524\}$ & 19686 & $\{-16405, \dots, 3280\}$\\
    \hline
    11 & 531441 & $\{-265720, \dots, 265720\}$ & 88575 & $\{-1, \dots , 88573\}$ & 59052 & $\{ -49120, \dots, 9841\}$\\
    \hline
    \end{tabular}
\caption{Patches of length $d^*_k$ (where $* \in \{1,4,7\}$) for iterations $k=0,1, \dots , 11$ with $Q=3$ and digit sets $\calD^1=\{-1,0,1\}$, $\calD^4=\{-1,0,4\}$ and $\calD^7=\{-1, 0 ,7\}$.}\label{tab:2}
\end{table}

Table~\ref{tab:2} displays the length of the longest consecutive patch of digits in $\calD^*_k$ denoted $d^*_k$ for all $k \in \{0,\dots,11\}$ where $\calD_0=\calD$. It also lists all consecutive patches of length $d^*_k$ in the column directly to the right. Highlighted in yellow is the observed consecutive patch $\{i,\dots,i+j\}$ of $\calD_k$, for the appropriate digit set, such that the consecutive patch of $\calD_{k+1}$ is $\{3i+3\ell-1,\dots,3i+3j+1$. Table 2 specifically looks at consecutive patches and their lengths for digit sets $\calD^1=\{-1,0,1\}$ (columns 2 and 3), $\calD^4=\{-1,0,4\}$ (columns 4 and 5), and $\calD^7=\{-1,0,7\}$ (columns 6 and 7). Recall we use the superscript to denote the last element of the digit set.

\newpage

\begin{table}[ht]
\centering
    \begin{tabular}{|c||c|c|c|c|c|c|}
    \hline
   $k$ & $d^{10}_{k}$ & $ \calD^{10}_k$ & $d^{13}_k$ & $\calD^{13}_k$ & $d^{16}_k$ & $\calD^{16}_k$\\
    \hline 
    \hline
    0  & 2 & $\{-1,0\}$ & 2 & $\{-1,0\}$ & 2 & $\{-1,0\}$\\
    \hline 
    1 &  2 & $\{-4,-3\}$ & 2 & $\{-4,-3\}$ & 2 & $\{-4,-3\}$ \\
         &   & $\{-1,0\}$ &  & $\{-1,0\}$ &  & $\{-1,0\}$\\
         &   & $\{29,30\}$ & & $\{38,39\}$&  & $\{47,48\}$\\
    \hline
    2 & \cellcolor{yellow} 6 & \cellcolor{yellow} $\{-4, \dots, 1 \}$ & 3 & $\{-1,...,1\}$ & 2 & $\{-13,-12\}$\\
     & & & & & & $\{-10,-9\}$\\
     & & & & & & $\{-4,-3\}$\\
     & & & & & & $\{-1,0\}$\\
     & & & & & & $\{38,39\}$\\
     & & & & & & $\{47,48\}$\\
     & & & & & & $\{140,141\}$\\
     & & & & & & $\{143,144\}$\\
     & & & & & & $\{191,192\}$\\
\hline
    3 & 9 & $\{-4, \dots ,4\}$ & 6 & $\{-1, \dots, 4\}$ & 6 & $\{-14,\dots, -9\}$ \\
    \hline
    4 & 18 & $\{-4,\dots,13\}$ & \cellcolor{yellow}8 & \cellcolor{yellow}$\{-1,\dots,6\}$ & 6 & $\{-95,\dots,-90\}$\\
      & & & & & & $\{-95,\dots,-90\}$\\
       & & & & & & $\{-14,\dots,-9\}$\\
        & & & & & & $\{-1282,\dots,-1287\}$\\
    \hline
    5 & 45 & $\{-4,\dots,40\}$ & 12 & $\{8, \dots, 19 \}$ & 8 & $\{110, \dots,117\}$\\
    \hline
    6 &  126 & $\{-4, \dots , 121\}$ & 24 & $\{35, \dots , 58\}$ & \cellcolor{yellow}11 & \cellcolor{yellow}$\{-340, \dots, -330\}$\\
     & & & & $\{77, \dots , 100\}$ &  & \\
    \hline
    7 & 369 & $\{-4, \dots , 364 \}$ & 60 & $\{116,\dots,175\}$ & 18 & $\{-1006, \dots, -989\}$\\
     &  & & & $\{242,\dots,301\}$ & & \\
    \hline
    8 & 1098 & $\{-4, \dots , 1093\}$ & 168 & $\{359, \dots,526\}$ & 39 & $\{-3004, \dots, -2666\}$ \\
      &  &  & & $\{737, \dots,904\}$ &  & \\
    \hline 
    9 & 3285 & $\{-4,\dots,3280\}$ & 492 & $\{1088,\dots,1579\}$ & 102 & $\{-8998, \dots, -8897 \}$\\
    &  & & & $\{2222,\dots,2713\}$ &  & \\
    \hline
    10 & 9846 & $\{-4, \dots, 9841\}$ & 1464 & $\{3275, \dots , 4738\}$ & 291 & $\{-26980, \dots, -26690\}$\\
    &  & &  & $\{6677, \dots , 8140\}$ &  & \\
    \hline
    11 & 29529 & $\{-4, \dots , 29524\}$ & 4380 & $\{9836, \dots, 14215\}$ & 858 & $\{-80926, \dots , -80069\}$\\
    & & & & $\{20042, \dots, 24421\}$ &  & \\
    \hline
    \end{tabular}
\caption{Patches of length $d^*_k$ (where $* \in \{10, 13, 16\}$) for iterations $k=0,1, \dots , 11$ with $Q=3$ and digit sets $\calD^{4}=\{-1,0,10\}$, $\calD^{5}=\{-1,0,13\}$, and $\calD^{6}=\{-1, 0 ,16\}$.}\label{tab:3}
\end{table}

Analogously, Table~\ref{tab:3} displays the length of the longest consecutive patch of digits for additional examples. Notably, we observe the phenomenon that there are multiple patches that exhibit the same length. We include the Tables~\ref{tab:2} and \ref{tab:3} to illustrate the general principle, noting that we may, of course, continue this calculation indefinitely. 

\section{Complexity}\label{sec:complexity}
Earlier, we wrote that ``One may assign colors or letters to each location and ask about which patterns may be obtained, reading off what we see from left to right.'' The substitution then can vary based on the letter at that particular location. Below, we formalize these notions, but it is worth keeping this casual explanation in mind as we do.

\begin{definition}
Let $\calA$ denote a finite set of \defword{letters}, which we refer to as the \defword{alphabet}. For the duration of this paper, $\calA:=\{a,b\}$.
\end{definition} 

\begin{definition}
Let $\omega:= \dots \omega_{-1} \omega_0 \omega_1 \dots$ be an infinite sequence so that $\omega_i \in \calA$ for $i \in \Z$. We say $w$ is a word of length $n$ in $\omega$ if there exists $j \in \mathbb{Z}$ so that $w_i=\omega_j+i$ for $i=0 \dots n-1$. Let $\calL_n(\Omega)$ denote the set of  words of length $n$ in $\omega$ for some $\omega \in \Omega$. Define $\calL(\Omega):=\bigcup_{n \in \mathbb{N}} \calL_n(\Omega)$. We refer to $\calL(\Omega)$ as the \defword{dictionary}.
\end{definition}

As you can see from this definition, these notions only make sense if there exist arbitrarily long patches, which motivates the previous work. Informally, a \defword{dictionary} is the set of all words that can be created in the central patch of the sequence. If you imagine the set of integers as a tape with letters at each location, the dictionary tells you what you can see at a window of a given length.

\begin{definition}
We define $p_\Omega(n):=|\calL_n(\Omega)|$. We refer to $p$ as the \defword{(word or factor) complexity}.
\end{definition}

\begin{definition}
Let $D=(d_0,d_1,\dots,d_{i})$ such that $d_i \in \calD$ for $i \in \{0, \dots , q-1\}$ and $d_0 < d_1 < \dots <d_{q-1}$. Suppose $a \mapsto a_0a_1\dots a_{i}$ and $b \mapsto b_0b_1\dots b_{i}$ where $a_i,b_i \in \calA$ for $i \in \{0, \dots , q-1\}$. We say \begin{align*}
    \calS(\ell,c) &= \begin{cases}
    \{(Q\ell+d_0,a_0),(Q\ell+d_1,a_1),\dots,(Q\ell+d_i,a_i)\} & \text{ if } c=a\\
    \{(Q\ell+d_0,b_0),(Q\ell+d_1,b_1),\dots,(Q\ell+d_i,b_i)\} & \text{ if } c=b   
    \end{cases}
\end{align*} for $ \ell \in \mathbb{Z}$ is a \defword{substitution rule}. This is an expanded definition from Section~\ref{sec:background}
\end{definition}

In this way, we assign a letter to each location and a different substitution rule based on the letter.

\begin{definition}
We say $\calS$ is a \defword{constant-length} substitution if the elements of $\calD$ are \defword{contiguous}.
\end{definition}

\begin{figure}[ht]
\begin{tikzpicture}
\filldraw[yellow!40!white] (0,0) rectangle (1,1);
\draw (0,0) rectangle (1,1);
\filldraw[green!40!white] (1,0) -- (3,0)-- (3,1) --  (12,1) -- (12,0) -- (13,0) -- (13,2) -- (1,2) -- (1,0) ;
\draw[thick] (1,0) -- (3,0)-- (3,1) --  (12,1) -- (12,0) -- (13,0) -- (13,2) -- (1,2) -- (1,0) ;
\draw (2,0) -- (2,1);
\filldraw[violet!40!white] (3,0) rectangle (4,1);
\draw (3,0) rectangle (4,1);
\filldraw[teal!40!white] (4,0) rectangle (6,1);
\draw (4,0) rectangle (5,1);
\draw (5,0) rectangle (6,1);
\filldraw[pink!40!white] (6,0) rectangle (7,1);
\draw (6,0) rectangle (7,1);
\filldraw[cyan!40!white] (7,0) rectangle (9,1);
\draw (7,0) rectangle (8,1);
\draw (8,0) rectangle (9,1);
\filldraw[red!40!white] (9,0) rectangle (10,1);
\draw (9,0) rectangle (10,1);
\filldraw[blue!40!white] (10,0) rectangle (12,1);
\draw (10,0) rectangle (11,1);
\draw (11,0) rectangle (12,1);
\filldraw[orange!40!white] (13,0) rectangle (15,1);
\draw (13,0) rectangle (14,1);
\draw (14,0) rectangle (15,1);
\draw (0,0) -- (0,-0.25);
    \draw[thick] (1,0) -- (1,-0.25);
    \draw[thick] (2,0) -- (2,-0.25);
    \draw (3,0) -- (3,-0.25);
    \draw (4,0) -- (4,-0.25);
    \draw (5,0) -- (5,-0.25);
    \draw (6,0) -- (6,-0.25);
    \draw (7,0) -- (7,-0.25);
    \draw (8,0) -- (8,-0.25);
    \draw (9,0) -- (9,-0.25);
    \draw (10,0) -- (10,-0.25);
    \draw (11,0) -- (11,-0.25);
    \draw[thick] (12,0) -- (12,-0.25);
    \draw (13,0) -- (13,-0.25);
    \draw (14,0) -- (14,-0.25);
    \node at (0,-0.5) {28};
    \node at (1,-0.5) {29};
    \node at (2,-0.5) {30};
    \node at (3,-0.5) {31};
    \node at (4,-0.5) {32};
    \node at (5,-0.5) {33};
    \node at (6,-0.5) {34};
    \node at (7,-0.5) {35};
    \node at (8,-0.5) {36};
    \node at (9,-0.5) {37};
    \node at (10,-0.5) {38};
    \node at (11,-0.5) {39};
    \node at (12,-0.5) {40};
    \node at (13,-0.5) {41};
    \node at (14,-0.5) {42};
\end{tikzpicture}
\caption{A length 9 word, in which each location color-coded, on top. Its image under $\calS^{10}$, also color-coded, below. The image of the block at location 10 is highlighted to show the complexity in adjacency structure.}\label{fig:adj}
\end{figure}
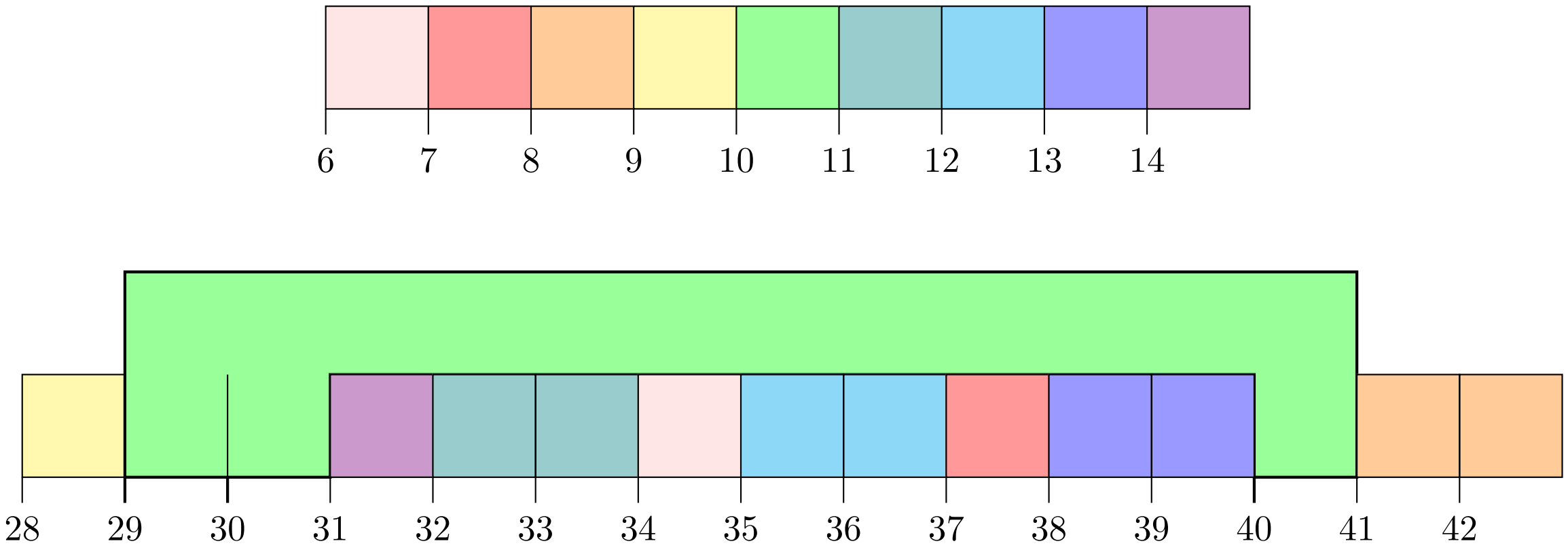

The contiguous case is what is generally referred to as a \defword{substitution}. The work in previous sections establishes the existence of growing patches so that we may investigate words of arbitrary length. Table~\ref{tab:complexity} summarizes our numerical observations ranging over all possible substitutions. Excluding degenerate cases of periodic sequences, there is some numerical evidence to suggest that in sense, the spacial complexity, in terms of the gapped digit tilings, results in greater word complexity. We include Figure~\ref{fig:adj} to illustrate the spacial complexity as illustrated by the adjacency structure.

\begin{figure}[ht]
\begin{tikzpicture}
    \filldraw[pink!40!white] (0,0) rectangle (1,1);
    \draw (0,0) rectangle (1,1);
    \filldraw[red!40!white] (1,0) rectangle (2,1);
    \draw (1,0) rectangle (2,1);
    \filldraw[orange!40!white] (2,0) rectangle (3,1);
    \draw (2,0) rectangle (3,1);
    \filldraw[yellow!40!white] (3,0) rectangle (4,1);
    \draw (3,0) rectangle (4,1);
    \filldraw[green!40!white] (4,0) rectangle (5,1);
    \draw (4,0) rectangle (5,1);
    \filldraw[teal!40!white] (5,0) rectangle (6,1);
    \draw (5,0) rectangle (6,1);
    \filldraw[cyan!40!white] (6,0) rectangle (7,1);
    \draw (6,0) rectangle (7,1);
    \filldraw[blue!40!white] (7,0) rectangle (8,1);
    \draw (7,0) rectangle (8,1);
    \filldraw[violet!40!white] (8,0) rectangle (9,1);
    \draw (8,0) rectangle (9,1);
    \draw (0,0) -- (0,-0.25);
    \draw (1,0) -- (1,-0.25);
    \draw (2,0) -- (2,-0.25);
    \draw (3,0) -- (3,-0.25);
    \draw (4,0) -- (4,-0.25);
    \draw (5,0) -- (5,-0.25);
    \draw (6,0) -- (6,-0.25);
    \draw (7,0) -- (7,-0.25);
    \draw (8,0) -- (8,-0.25);
    \node at (0,-0.5) {6};
    \node at (1,-0.5) {7};
    \node at (2,-0.5) {8};
    \node at (3,-0.5) {9};
    \node at (4,-0.5) {10};
    \node at (5,-0.5) {11};
    \node at (6,-0.5) {12};
    \node at (7,-0.5) {13};
    \node at (8,-0.5) {14};
\end{tikzpicture}
\end{figure}

\begin{table}[ht]
\centering
\resizebox{\textwidth}{!}{\begin{tabular}{|c|c||c|c|c|c|}
   \hline
    $a_1,a_2,a_3$ & $b_1,b_2,b_3$ & $(p_{\calS^1(2)},p_{\calS^1(3)}, \dots,p_{\calS^1(10)})$ & $(p_{\calS^4(2)},p_{\calS^4(3)}, \dots,p_{\calS^4(10)})$ & $(p_{\calS^7(2)},p_{\calS^7(3)}, \dots,p_{\calS^7(10)})$ &
    $(p_{\calS^{10}(2)},p_{\calS^{10}(3)}, \dots,p_{\calS^{10}(10)})$\\
    \hline
    $a,a,a$ & $a,a,a$ & (1, 1, 1, 1, 1, 1, 1, 1, 1) & (1, 1, 1, 1, 1, 1, 1, 1, 1) & (1, 1, 1, 1, 1, 1, 1, 1, 1) & (1, 1, 1, 1, 1, 1, 1, 1, 1)\\
    $a,a,a$ & $a,a,b$ & (1, 1, 1, 1, 1, 1, 1, 1, 1) & (1, 1, 1, 1, 1, 1, 1, 1, 1) & (1, 1, 1, 1, 1, 1, 1, 1, 1) & (1, 1, 1, 1, 1, 1, 1, 1, 1)\\
    $a,a,a$ & $a,b,a$ & (1, 1, 1, 1, 1, 1, 1, 1, 1) & (1, 1, 1, 1, 1, 1, 1, 1, 1) & (1, 1, 1, 1, 1, 1, 1, 1, 1) & (1, 1, 1, 1, 1, 1, 1, 1, 1)\\
    $a,a,a$ & $b,a,a$ & (1, 1, 1, 1, 1, 1, 1, 1, 1) & (1, 1, 1, 1, 1, 1, 1, 1, 1) & (1, 1, 1, 1, 1, 1, 1, 1, 1) & (1, 1, 1, 1, 1, 1, 1, 1, 1)\\
    $a,a,a$ & $a,b,b$ & (1, 1, 1, 1, 1, 1, 1, 1, 1) & (1, 1, 1, 1, 1, 1, 1, 1, 1) & (1, 1, 1, 1, 1, 1, 1, 1, 1) & (1, 1, 1, 1, 1, 1, 1, 1, 1)\\
    $a,a,a$ & $b,a,b$ & (1, 1, 1, 1, 1, 1, 1, 1, 1) & (1, 1, 1, 1, 1, 1, 1, 1, 1) & (1, 1, 1, 1, 1, 1, 1, 1, 1) & (1, 1, 1, 1, 1, 1, 1, 1, 1)\\
    $a,a,a$ & $b,b,a$ & (1, 1, 1, 1, 1, 1, 1, 1, 1) & (1, 1, 1, 1, 1, 1, 1, 1, 1) & (1, 1, 1, 1, 1, 1, 1, 1, 1) & (1, 1, 1, 1, 1, 1, 1, 1, 1)\\
    $a,a,a$ & $b,b,b$ & (1, 1, 1, 1, 1, 1, 1, 1, 1) & (1, 1, 1, 1, 1, 1, 1, 1, 1) & (1, 1, 1, 1, 1, 1, 1, 1, 1) & (1, 1, 1, 1, 1, 1, 1, 1, 1)\\
    $a,a,b$ & $a,a,a$ & (3, 4, 6, 8, 9, 10, 11, 12, 14) & (3, 4, 6, 8, 9, 10, 11, 12, 14) & (3, 4, 6, 8, 9, 10, 11, 12, 14) & (3, 4, 6, 8, 9, 10, 11, 12, 14)\\
    $a,a,b$ & $a,a,b$ & (3, 3, 3, 3, 3, 3, 3, 3, 3) & (3, 3, 3, 3, 3, 3, 3, 3, 3) & (3, 3, 3, 3, 3, 3, 3, 3, 3) & (3, 3, 3, 3, 3, 3, 3, 3, 3)\\
    $a,a,b$ & $a,b,a$ & (3, 5, 7, 9, 11, 13, 15, 17, 19) & (4, 7, 13, 18, 25, 32, 39, 44, 49) & (4, 7, 13, 22, 35, 53, 64, 78, 90) & (4, 7, 13, 22, 34, 52, 75, 102, 138)\\
    $a,a,b$ & $b,a,a$ & (4, 6, 9, 12, 15, 18, 21, 24, 27) & (4, 7, 13, 22, 29, 37, 47, 57, 66) & (4, 7, 13, 23, 36, 54, 75, 88, 99) & (4, 7, 13, 22, 34, 52, 75, 102, 138)\\
    $a,a,b$ & $a,b,b$ & (4, 6, 8, 10, 12, 14, 16, 18, 20) & (4, 6, 8, 10, 12, 14, 16, 18, 20) & (4, 6, 8, 10, 12, 14, 16, 18, 20) & (4, 6, 8, 10, 12, 14, 16, 18, 20)\\
    $a,a,b$ & $b,a,b$ & (4, 6, 8, 10, 12, 14, 16, 18, 20) & (4, 6, 8, 10, 12, 14, 16, 18, 20) & (4, 6, 8, 10, 12, 14, 16, 18, 20) & (4, 6, 8, 10, 12, 14, 16, 18, 20)\\
    $a,a,b$ & $b,b,a$ & (4, 8, 12, 16, 20, 24, 28, 32, 36) & (4, 8, 14, 20, 28, 36, 44, 52, 60) & (4, 8, 14, 26, 42, 62, 79, 98, 115) & (4, 8, 14, 26, 44, 70, 103, 139, 182)\\
    $a,a,b$ & $b,b,b$ & (3, 3, 3, 3, 3, 3, 3, 3, 3) & (3, 3, 3, 3, 3, 3, 3, 3, 3) & (3, 3, 3, 3, 3, 3, 3, 3, 3) & (3, 3, 3, 3, 3, 3, 3, 3, 3)\\
    $a,b,a$ & $a,a,a$ & (3, 4, 6, 8, 9, 10, 11, 12, 14) & (3, 4, 6, 8, 9, 10, 11, 12, 14) & (3, 4, 6, 8, 9, 10, 11, 12, 14) & (3, 4, 6, 8, 9, 10, 11, 12, 14)\\
    $a,b,a$ & $a,a,b$ & (3, 5, 7, 9, 11, 13, 15, 17, 19) & (4, 7, 13, 18, 25, 32, 39, 44, 49) & (4, 7, 13, 22, 35, 53, 64, 78, 90) & (4, 7, 13, 22, 34, 52, 74, 100, 133)\\
    $a,b,a$ & $a,b,a$ & (3, 3, 3, 3, 3, 3, 3, 3, 3) & (3, 3, 3, 3, 3, 3, 3, 3, 3) & (3, 3, 3, 3, 3, 3, 3, 3, 3) & (3, 3, 3, 3, 3, 3, 3, 3, 3)\\
    $a,b,a$ & $b,a,a$ & (3, 5, 7, 9, 11, 13, 15, 17, 19) & (3, 5, 7, 9, 11, 13, 15, 17, 19) & (3, 5, 7, 9, 11, 13, 15, 17, 19) & (3, 5, 7, 9, 11, 13, 15, 17, 19)\\
    $a,b,a$ & $a,b,b$ & (4, 6, 8, 10, 12, 14, 16, 18, 20) & (4, 6, 8, 10, 12, 14, 16, 18, 20) & (4, 6, 8, 10, 12, 14, 16, 18, 20) & (4, 6, 8, 10, 12, 14, 16, 18, 20)\\
    $a,b,a$ & $b,a,b$ & (2, 2, 2, 2, 2, 2, 2, 2, 2) & (2, 2, 2, 2, 2, 2, 2, 2, 2) & (2, 2, 2, 2, 2, 2, 2, 2, 2) & (2, 2, 2, 2, 2, 2, 2, 2, 2)\\
    $a,b,a$ & $b,b,a$ & (4, 6, 8, 10, 12, 14, 16, 18, 20) & (4, 6, 8, 10, 12, 14, 16, 18, 20) & (4, 6, 8, 10, 12, 14, 16, 18, 20) & (4, 6, 8, 10, 12, 14, 16, 18, 20)\\
    $a,b,a$ & $b,b,b$ & (3, 5, 7, 9, 11, 13, 15, 17, 19) & (3, 4, 5, 6, 8, 10, 12, 14, 16) & (1, 1, 1, 1, 1, 1, 1, 1, 1) & (4, 6, 8, 10, 12, 14, 16, 18, 20)\\
    $b,a,a$ & $a,a,a$ & (3, 4, 6, 8, 9, 10, 11, 12, 14) & (3, 4, 6, 8, 9, 10, 11, 12, 14) & (3, 4, 6, 8, 9, 10, 11, 12, 14) & (3, 4, 6, 8, 9, 10, 11, 12, 14)\\
    $b,a,a$ & $a,a,b$ & (4, 6, 9, 12, 15, 18, 21, 24, 27) & (4, 7, 13, 22, 29, 37, 47, 57, 66) & (4, 7, 13, 23, 36, 54, 75, 88, 99) & (4, 7, 13, 22, 34, 52, 75, 102, 138)\\
    $b,a,a$ & $a,b,a$ & (3, 5, 7, 9, 11, 13, 15, 17, 19) & (3, 5, 7, 9, 11, 13, 15, 17, 19) & (3, 5, 7, 9, 11, 13, 15, 17, 19) & (3, 5, 7, 9, 11, 13, 15, 17, 19)\\
    $b,a,a$ & $b,a,a$ & (3, 3, 3, 3, 3, 3, 3, 3, 3) & (3, 3, 3, 3, 3, 3, 3, 3, 3) & (3, 3, 3, 3, 3, 3, 3, 3, 3) & (3, 3, 3, 3, 3, 3, 3, 3, 3)\\
    $b,a,a$ & $a,b,b$ & (4, 8, 12, 16, 20, 24, 28, 32, 36) & (2, 2, 2, 2, 2, 2, 2, 2, 2) & (4, 8, 14, 26, 42, 62, 79, 98, 117) & (2, 2, 2, 2, 2, 2, 2, 2, 2)\\
    $b,a,a$ & $b,a,b$ & (4, 6, 8, 10, 12, 14, 16, 18, 20) & (4, 6, 8, 10, 12, 14, 16, 18, 20) & (4, 6, 8, 10, 12, 14, 16, 18, 20) & (4, 6, 8, 10, 12, 14, 16, 18, 20)\\
    $b,a,a$ & $b,b,a$ & (4, 6, 8, 10, 12, 14, 16, 18, 20) & (4, 6, 8, 10, 12, 14, 16, 18, 20) & (4, 6, 8, 10, 12, 14, 16, 18, 20) & (4, 6, 8, 10, 12, 14, 16, 18, 20)\\
    $b,a,a$ & $b,b,b$ & (4, 6, 8, 10, 12, 14, 16, 18, 20) & (3, 4, 5, 7, 9, 11, 13, 15, 17) & (3, 4, 5, 6, 7, 8, 10, 12, 14) & (3, 4, 5, 6, 7, 8, 9, 10, 11)\\
    $a,b,b$ & $a,a,a$ & (4, 6, 8, 10, 13, 16, 18, 20, 22) & (4, 7, 13, 18, 25, 32, 39, 44, 49) & (4, 7, 13, 23, 37, 57, 69, 80, 91) & (4, 7, 13, 21, 33, 54, 75, 101, 141)\\
    $a,b,b$ & $a,a,b$ & (4, 6, 8, 10, 12, 14, 16, 18, 20) & (4, 6, 8, 10, 12, 14, 16, 18, 20) & (4, 6, 8, 10, 12, 14, 16, 18, 20) & (4, 6, 8, 10, 12, 14, 16, 18, 20)\\
    $a,b,b$ & $a,b,a$ & (4, 6, 8, 10, 12, 14, 16, 18, 20) & (4, 6, 8, 10, 12, 14, 16, 18, 20) & (4, 6, 8, 10, 12, 14, 16, 18, 20) & (4, 6, 8, 10, 12, 14, 16, 18, 20)\\
    $a,b,b$ & $b,a,a$ & (4, 8, 12, 16, 20, 24, 28, 32, 36) & (2, 2, 2, 2, 2, 2, 2, 2, 2) & (4, 8, 14, 26, 42, 62, 79, 98, 117) & (2, 2, 2, 2, 2, 2, 2, 2, 2)\\
    $a,b,b$ & $a,b,b$ & (3, 3, 3, 3, 3, 3, 3, 3, 3) & (3, 3, 3, 3, 3, 3, 3, 3, 3) & (3, 3, 3, 3, 3, 3, 3, 3, 3) & (3, 3, 3, 3, 3, 3, 3, 3, 3)\\
    $a,b,b$ & $b,a,b$ & (3, 5, 7, 9, 11, 13, 15, 17, 19) & (3, 5, 7, 9, 11, 13, 15, 17, 19) & (3, 5, 7, 9, 11, 13, 15, 17, 19) & (3, 5, 7, 9, 11, 13, 15, 17, 19)\\
    $a,b,b$ & $b,b,a$ & (4, 6, 9, 12, 15, 18, 21, 24, 27) & (4, 7, 13, 22, 29, 37, 47, 57, 66) & (4, 7, 13, 23, 36, 54, 75, 88, 99) & (4, 7, 13, 22, 34, 52, 75, 102, 138)\\
    $a,b,b$ & $b,b,b$ & (1, 1, 1, 1, 1, 1, 1, 1, 1) & (1, 1, 1, 1, 1, 1, 1, 1, 1) & (1, 1, 1, 1, 1, 1, 1, 1, 1) & (1, 1, 1, 1, 1, 1, 1, 1, 1)\\
    $b,a,b$ & $a,a,a$ & (4, 7, 10, 14, 18, 21, 24, 27, 30) & (4, 7, 13, 22, 30, 38, 48, 57, 66) & (4, 7, 13, 21, 33, 54, 75, 87, 99) & (4, 7, 13, 23, 37, 57, 80, 105, 148)\\
    $b,a,b$ & $a,a,b$ & (4, 6, 8, 10, 12, 14, 16, 18, 20) & (4, 6, 8, 10, 12, 14, 16, 18, 20) & (4, 6, 8, 10, 12, 14, 16, 18, 20) & (4, 6, 8, 10, 12, 14, 16, 18, 20)\\
    $b,a,b$ & $a,b,a$ & (2, 2, 2, 2, 2, 2, 2, 2, 2) & (4, 8, 14, 20, 28, 36, 44, 52, 60) & (2, 2, 2, 2, 2, 2, 2, 2, 2) & (4, 8, 14, 26, 44, 70, 104, 142, 188)\\
    $b,a,b$ & $b,a,a$ & (4, 6, 8, 10, 12, 14, 16, 18, 20) & (4, 6, 8, 10, 12, 14, 16, 18, 20) & (4, 6, 8, 10, 12, 14, 16, 18, 20) & (4, 6, 8, 10, 12, 14, 16, 18, 20)\\
    $b,a,b$ & $a,b,b$ & (3, 5, 7, 9, 11, 13, 15, 17, 19) & (3, 5, 7, 9, 11, 13, 15, 17, 19) & (3, 5, 7, 9, 11, 13, 15, 17, 19) & (3, 5, 7, 9, 11, 13, 15, 17, 19)\\
    $b,a,b$ & $b,a,b$ & (3, 3, 3, 3, 3, 3, 3, 3, 3) & (3, 3, 3, 3, 3, 3, 3, 3, 3) & (3, 3, 3, 3, 3, 3, 3, 3, 3) & (3, 3, 3, 3, 3, 3, 3, 3, 3)\\
    $b,a,b$ & $b,b,a$ & (3, 5, 7, 9, 11, 13, 15, 17, 19) & (4, 7, 13, 18, 25, 32, 39, 44, 49) & (4, 7, 13, 22, 35, 53, 63, 76, 87) & (4, 7, 13, 22, 34, 52, 75, 102, 138)\\
    $b,a,b$ & $b,b,b$ & (3, 3, 3, 3, 3, 3, 3, 3, 3) & (3, 3, 3, 3, 3, 3, 3, 3, 3) & (3, 3, 3, 3, 3, 3, 3, 3, 3) & (3, 3, 3, 3, 3, 3, 3, 3, 3)\\
    $b,b,a$ & $a,a,a$ & (4, 6, 8, 10, 13, 16, 18, 20, 22) & (4, 6, 8, 10, 13, 16, 18, 20, 22) & (4, 6, 8, 10, 13, 16, 18, 20, 22) & (4, 6, 8, 10, 13, 16, 18, 20, 22)\\
    $b,b,a$ & $a,a,b$ & (4, 8, 12, 16, 20, 24, 28, 32, 36) & (4, 8, 14, 20, 28, 36, 44, 52, 60) & (4, 8, 14, 26, 42, 62, 79, 98, 115) & (4, 8, 14, 26, 44, 70, 103, 139, 182)\\
    $b,b,a$ & $a,b,a$ & (4, 6, 8, 10, 12, 14, 16, 18, 20) & (4, 6, 8, 10, 12, 14, 16, 18, 20) & (4, 6, 8, 10, 12, 14, 16, 18, 20) & (4, 6, 8, 10, 12, 14, 16, 18, 20)\\
    $b,b,a$ & $b,a,a$ & (4, 6, 8, 10, 12, 14, 16, 18, 20) & (4, 6, 8, 10, 12, 14, 16, 18, 20) & (4, 6, 8, 10, 12, 14, 16, 18, 20) & (4, 6, 8, 10, 12, 14, 16, 18, 20)\\
    $b,b,a$ & $a,b,b$ & (4, 6, 9, 12, 15, 18, 21, 24, 27) & (4, 7, 13, 22, 29, 37, 47, 57, 66) & (4, 7, 13, 23, 36, 54, 75, 88, 99) & (4, 7, 13, 22, 34, 52, 75, 101, 134)\\
    $b,b,a$ & $b,a,b$ & (3, 5, 7, 9, 11, 13, 15, 17, 19) & (4, 7, 13, 18, 25, 32, 39, 44, 49) & (4, 7, 13, 22, 35, 53, 64, 78, 90) & (4, 7, 13, 22, 34, 52, 75, 102, 136)\\
    $b,b,a$ & $b,b,a$ & (3, 3, 3, 3, 3, 3, 3, 3, 3) & (3, 3, 3, 3, 3, 3, 3, 3, 3) & (3, 3, 3, 3, 3, 3, 3, 3, 3) & (3, 3, 3, 3, 3, 3, 3, 3, 3)\\
    $b,b,a$ & $b,b,b$ & (2, 2, 2, 2, 2, 2, 2, 2, 2) & (2, 2, 2, 2, 2, 2, 2, 2, 2) & (2, 2, 2, 2, 2, 2, 2, 2, 2) & (2, 2, 2, 2, 2, 2, 2, 2, 2)\\
    $b,b,b$ & $a,a,a$ & (1, 1, 1, 1, 1, 1, 1, 1, 1) & (1, 1, 1, 1, 1, 1, 1, 1, 1) & (1, 1, 1, 1, 1, 1, 1, 1, 1) & (1, 1, 1, 1, 1, 1, 1, 1, 1)\\
    $b,b,b$ & $a,a,b$ & (4, 6, 8, 10, 13, 16, 18, 20, 22) & (4, 6, 8, 10, 13, 16, 18, 20, 22) & (4, 6, 8, 10, 13, 16, 18, 20, 22) & (4, 6, 8, 10, 13, 16, 18, 20, 22)\\
    $b,b,b$ & $a,b,a$ & (4, 7, 10, 14, 18, 21, 24, 27, 30) & (4, 7, 13, 22, 30, 38, 48, 57, 66) & (4, 7, 13, 21, 33, 54, 75, 87, 99) & (4, 7, 13, 23, 37, 57, 80, 105, 148)\\
    $b,b,b$ & $b,a,a$ & (4, 6, 8, 10, 13, 16, 18, 20, 22) & (4, 7, 13, 18, 25, 32, 39, 44, 49) & (4, 7, 13, 23, 37, 57, 69, 82, 95) & (4, 7, 13, 21, 33, 54, 75, 101, 141)\\
    $b,b,b$ & $a,b,b$ & (3, 4, 6, 8, 9, 10, 11, 12, 14) & (3, 4, 6, 8, 9, 10, 11, 12, 14) & (3, 4, 6, 8, 9, 10, 11, 12, 14) & (3, 4, 6, 8, 9, 10, 11, 12, 14)\\
    $b,b,b$ & $b,a,b$ & (3, 4, 6, 8, 9, 10, 11, 12, 14) & (3, 4, 6, 8, 9, 10, 11, 12, 14) & (3, 4, 6, 8, 9, 10, 11, 12, 14) & (3, 4, 6, 8, 9, 10, 11, 12, 14)\\
    $b,b,b$ & $b,b,a$ & (3, 4, 6, 8, 9, 10, 11, 12, 14) & (3, 4, 6, 8, 9, 10, 11, 12, 14) & (3, 4, 6, 8, 9, 10, 11, 12, 14) & (3, 4, 6, 8, 9, 10, 11, 12, 14)\\
    $b,b,b$ & $b,b,b$ & (1, 1, 1, 1, 1, 1, 1, 1, 1) & (1, 1, 1, 1, 1, 1, 1, 1, 1) & (1, 1, 1, 1, 1, 1, 1, 1, 1) & (1, 1, 1, 1, 1, 1, 1, 1, 1)\\
   \hline
\end{tabular}}
\caption{Complexities for digit substitutions with $Q=3$ and digit sets $\calD^1=\{-1,0,1\}$, $\calD^4=\{-1,0,4\}$, $\calD^7=\{-1,0,7\}$, and $\calD^{10}=\{-1,0,10\}$.}\label{tab:complexity}
\end{table}


\begin{thebibliography}{1}
\bibitem{FMY26}
Natalie~Priebe Frank, May Mei, and Kitty Yang.
\newblock ({D}on't) mind the gap: Complexity of gapped digit substitutions.
\newblock {\em Mathematics Magazine}, 98(3), 2025.
\end{thebibliography}
\end{document}